\documentclass[11pt]{amsart}
\usepackage[T1]{fontenc}
\usepackage[margin=1in]{geometry}
\usepackage[utf8]{inputenc}
\usepackage{lmodern,amsmath,amssymb,amsthm,mathtools}
\usepackage{microtype,enumitem,booktabs,tabularx}
\usepackage{xcolor}
\definecolor{MidnightBlue}{cmyk}{0.98,0.13,0,0.43}
\usepackage{tikz-cd}
\PassOptionsToPackage{hypertexnames=false}{hyperref}
\usepackage{bookmark}
\usepackage{hyperref}
\hypersetup{
    colorlinks=true,
    linkcolor=MidnightBlue,
    citecolor=MidnightBlue,
    urlcolor=MidnightBlue
}
\numberwithin{equation}{section}
\newtheorem{theorem}{Theorem}[section]

\newtheorem{proposition}{Proposition}[section]
\newtheorem{lemma}{Lemma}[section]

\newtheorem{corollary}[theorem]{Corollary}
\theoremstyle{definition}

\theoremstyle{remark}

\newcommand{\C}{\mathbb C}
\newcommand{\D}{\mathbb D}
\newcommand{\T}{\mathbb T}

\newcommand{\E}{\mathbb E}

\DeclareMathOperator{\supp}{supp}

\setlist[enumerate]{label=\textup{(\roman*)},leftmargin=*,itemsep=3pt}
\title{On the boundary distributions for Hardy functions}
\author{Xiangdi Fu, Dilong Li and Kenan Zhang}
\date{}
\hypersetup{
  pdftitle={On the boundary distributions for Hardy functions},
  pdfauthor={Xiangdi Fu, Dilong Li, Kenan Zhang}
}


\begin{document}

\begin{abstract}
  A complete characterization of the boundary distributions of Hardy functions is given, resolving a problem posed by Carl Sundberg. The proof is based on the existence of independent inner functions established recently, which makes it possible to lift Sundberg's problem from the Hardy spaces on the unit circle to the Hardy spaces on the infinite-dimensional torus, where the analytic martingale structure can be exploited.
\end{abstract}

\maketitle

\tableofcontents

\section{Introduction}

We choose to open this introduction by stating the main results as clearly and promptly as possible, and then return to the history and background of the problem, giving particular attention to the contributions of our predecessors, and to the ideas that we (and Astra) owe to them. It is in light of
their work that we explain what is new in this note.

\subsection{Notation and main results}
Let $\D$ be the open unit disk, and let $\T=\partial \D$ be the unit circle, equipped with the normalized Lebesgue measure $dm$. For $0 < p \leq \infty$, the classical Hardy space $H^p(\T)$ is defined to be the closure ($w^*$-closure if $p=\infty$) in $L^p(\T)$ of analytic polynomials. As usual, any function $f\in H^p(\T)$ is identified with its analytic extension in $\D$, and all the terminology of this note follows Rudin's monograph \cite{Rudin1969}; see also \cite{Garnett,Hoffman}.

We are interested in the \emph{distributions} of these Hardy functions. Recall that for a complex random variable $X$ on a probability space $(\Omega,\mathbb P)$, the distribution of $X$, denoted by $\mu_X$, is the pushforward measure of $\mathbb P$ under $X$ defined as $$\mu_X(E): = \mathbb P\big( X\in E\big), \quad E\subset \C \,\, \text{Borel}.$$ If we naturally view any $f\in L^p(\T)$ as a random variable on $(\T,m)$, then for any Borel probability measure $\mu$ on $\C$, it is clear that $$\mu=\mu_f \,\,\text{for some } f\in L^p(\T) \quad \Longleftrightarrow\quad z \in L^p(\mu).$$ 
So the central problem is how the analyticity of a function is reflected in its distribution.
\begin{quote}
  \textbf{Problem A:} \emph{Let $\mu$ be a Borel probability measure on $\C$ such that
  $z\in L^p(\mu)$. We wish to find necessary and sufficient conditions on $\mu$
  under which $\mu=\mu_f$ for some $f\in H^p(\T)$.}
\end{quote} 
By subtracting a constant, we may restrict our attention to the functions in $$H^p_0(\T):= \left\{ f\in H^p(\T): f(0)=0 \right\}.$$ In fact, as pointed out by Sundberg \cite{Sundberg} and Bishop \cite{Bishop2005}, the analyticity of $\mu$ is reflected in its \emph{logarithmic potential} $U_\mu: \C \to [-\infty, +\infty)$, defined by $$U_\mu(w):=\int_\C\log|w-z|\,d\mu(z),\qquad w\in\C.
$$
Here we make the convention that $\log 0:=-\infty$. Note that $U_\mu$ is well defined as long as $\log(1+|z|)$ is integrable with respect to $\mu$. More generally, for a random variable $X$ with $\E \log (1+|X|)<\infty$, we simply denote by $U_X$ the logarithmic potential of $\mu_X$. It is easy to verify that $U_X: \C \to [-\infty, +\infty)$ is always upper semicontinuous.

The main result of this note gives the required necessary and sufficient conditions in Problem A. The precise statement is as follows.

\begin{theorem}\label{thm:main}
Let $0<p\leq\infty$, and let $\mu$ be a Borel probability measure on $\C$ satisfying $z \in L^p(\mu)$. Then there exists a nonzero
$f\in H^p_0(\T)$ with $\mu_f=\mu$ if and only if the logarithmic potential of $\mu$ satisfies the following conditions:
\begin{itemize} 
    \item [(\textbf{S1})] $U_\mu(w) \geq \log |w|$ for all $w\in \C$. 
    \item [(\textbf{S2})] $\inf_{w\in \C} U_\mu(w) > -\infty.$ 
    \item[(\textbf{S3})] The set of discontinuities of $U_\mu$ is polar (i.e., has logarithmic capacity zero).
\end{itemize}
\end{theorem} 

For convenience, we adopt the following definition: a Borel set $E\subset\C$ is called \emph{polar} if every probability
measure $\nu$ supported on a compact subset of $E$ has infinite
logarithmic energy, that is,
$$
   \iint_{\C^2}\log\frac{1}{|z-w|}\,d\nu(z)\,d\nu(w)=+\infty.
$$ 
We refer the reader to \cite{Ransford} for equivalent characterizations of polar sets, and for further background on the potential theory in the plane.

\subsection{The characterizations of Sundberg and Bishop.}
In fact, Problem A (in the case $p=\infty$) was posed in 2003 by C. Sundberg \cite{Sundberg}, who pointed out that if $\mu=\mu_f$ for some nonzero $f\in H^\infty_0(\T)$, then $\mu$ satisfies the conditions (\textbf{S1}) and (\textbf{S2}) in Theorem \ref{thm:main}, as well as the condition (\textbf{S0}) stated below:
\begin{itemize}
  \item [(\textbf{S0})] $\int_\C z^k d \mu(z) = 0$ for $k\geq 1$. This means $\mu$ represents the origin.
\end{itemize} 
In that paper, Sundberg made the following conjecture.
\begin{quote}
    \textbf{Sundberg's conjecture:} the necessary conditions (\textbf{S0}), (\textbf{S1}) and (\textbf{S2}) are also sufficient for a compactly supported $\mu$ to be an $H^\infty_0(\T)$ distribution.
\end{quote} 

\noindent As evidence, Sundberg proved that if $\mu$ is a compactly supported measure satisfying (\textbf{S0}), (\textbf{S1}) and (\textbf{S2}), then $\mu$ can be well approximationed by a sequence of $H^\infty_0(\T)$ distributions; see \cite[Theorem~1]{Sundberg} for a precise statement. Based on this result, Sundberg further proved that there exists an $f\in H^\infty_0(\T)$ whose distribution is exactly one-half of normalized Lebesgue measure on $\T$ and one-half of normalized Lebesgue measure on $\{z\in \C : |z|=2\}$; see \cite[Theorem~2]{Sundberg}. This disproved a conjecture of W. Rudin asserting that a function in $H^\infty_0(\T)$ with mutually orthogonal powers must be a constant multiple of an inner function. 

It should be noted that Rudin's conjecture was also disproved by C. J. Bishop \cite{Bishop2005} independently. Moreover, Bishop's results imply that Sundberg's conjecture is true if one further assumes $\mu$ is rotation invariant. 

We also note that the work of Sundberg~\cite{Sundberg} and Bishop~\cite{Bishop2005}
inspired further work on Rudin's orthogonality problem on other function spaces, and also found important applications in the study of composition operators; see \cite{CCG,GZ,LQR} and the references therein.

Let us now take a closer look at Sundberg's conditions (\textbf{S0})--(\textbf{S2}).

\smallskip
\noindent \textit{The implication (S1) $\Longrightarrow$ (S0).} In fact, as may already be known to experts, Sundberg's condition (\textbf{S1}) implies (\textbf{S0}) if $\mu$ is compactly supported. To see this, note that the logarithmic potential of normalized arclength measure on the unit circle is given by
\begin{align}\label{eq:sphere-potential}
  \int_\T \log |z-w|\,d m(z)= \log \max\{|w|, 1\}.
\end{align} Now assume $\mu$ is compactly supported and satisfies (\textbf{S1}). Then we can choose $r$ sufficiently large so that $|z-r\zeta|>1$ for all $z\in \supp\mu$ and $\zeta \in \T$. Then it follows from Fubini's theorem and \eqref{eq:sphere-potential} that 
$$
  \int_\T U_\mu(r\zeta) \,d m(\zeta)= \int_\C \int_\T \log |z-r\zeta| \,d m(\zeta) \,d \mu(z)= \log r.
$$ Since $U_\mu(r\zeta) \geq \log r$ and $\zeta \mapsto U_\mu(r\zeta)$ is continuous on $\T$, we conclude that $U_\mu(r\zeta)= \log r$ for $\zeta\in \T$. Meanwhile, expanding the logarithm one obtains

$$U_\mu(r\zeta)=\log r - \operatorname{Re}\sum_{k=1}^{\infty}
       \frac{1}{k r^k\zeta^k}\int_\C z^k\,d\mu(z).
$$
This implies $\int_\C z^k \,d \mu(z)=0$ for $k\geq 1$, thereby establishing (\textbf{S0}). Note that the above argument is automatic when $p=\infty$.

This implication allows us to omit the condition (\textbf{S0}) when considering Sundberg's conjecture. Furthermore, there is also no need to consider (\textbf{S0}) when we discuss Problem~A in the case $0<p<\infty$, since we cannot guarantee that $z^k$ is integrable with respect to $\mu$ when $k$ is large.

\smallskip
\noindent \textit{Failure of Sundberg's conjecture.} It turns out that Sundberg's conditions (\textbf{S1}) and (\textbf{S2}) do not suffice to ensure that a compactly supported probability measure $\mu$ is an $H^\infty(\T)$ distribution; a simple example will be given in the \hyperref[app:counterexample]{Appendix}. The underlying reason why Sundberg's conjecture fails is that the potential of a Hardy distribution has one more regularity property, which is exactly (\textbf{S3}) in Theorem~\ref{thm:main}. 

The necessity of all three conditions (\textbf{S1})--(\textbf{S3}) follows from the classical results on the Nevanlinna-Smirnov class. The proof is included in Section \ref{sec:necessity}.

\subsection{The sufficiency of (\textbf{S1})--(\textbf{S3}): main tools and proof sketch.}\label{sec:intro-sufficiency}

The proof of the sufficiency part of Theorem~\ref{thm:main} lies at the heart of this note. In this section we introduce the key tools and outline the main steps of the proof.

\smallskip
\noindent \textit{The existence of independent inner functions.}  A function $\varphi \in H^\infty(\T)$ is called inner if $|\varphi|=1$ almost everywhere on $\T$. Recently, it was established in \cite{FGLQ} that there exist two inner functions, both vanishing at the origin, such that they are independent when viewed as random variables on the probability space $(\T,m)$. Moreover, as observed by Richards \cite{Richards}, if $\varphi$ and $\psi$ are a pair of independent inner functions vanishing at the origin, then the functions $$\varphi_n : = \varphi \circ \psi^{\circ n}$$ form a sequence of jointly independent Steinhaus variables. In particular, the joint distribution of $(\varphi_n)_{n\geq 1}$ is exactly the normalized Haar measure $m_\infty$ on $\T^\infty$. This produces a measure-preserving map from $\T$ to $\T^\infty$.

\begin{lemma}\label{lem:independent-inner-function-cor} Let $\varphi$ and $\psi$ be two fixed independent inner functions vanishing at the origin. Then the map $$\Phi: \T \to \T^\infty; \quad z \mapsto \big( \varphi\circ \psi^{\circ n}(z)\big)_{n\geq 1}$$ preserves the Haar measure.
\end{lemma}
\noindent We refer to \cite{FGLQ} for a detailed discussion of these facts and for
more information about independent inner functions.

\smallskip
\noindent\textit{Hardy spaces on the infinite torus.} Lemma \ref{lem:independent-inner-function-cor} allows us to \emph{lift the study of $H^p(\T)$ distributions to $H^p(\T^\infty)$ distributions}, where $H^p(\T^\infty)$ is the \emph{Hardy space on the infinite-dimensional torus}, defined to be the closure in $L^p(\T^\infty)$ ($w^*$-closure if $p=\infty$) of analytic polynomials. Indeed, for any $F\in H^p(\T^\infty)$, the function $f:= F\circ \Phi \in H^p(\T)$ and $\mu_f=\mu_F$. Thus every $H^p(\T^\infty)$ distribution is an $H^p(\T)$ distribution. The converse is also true, since $H^p(\T)$ is naturally identified with a subspace of $H^p(\T^\infty)$. We refer to \cite{CG86,DGMS,HLS,QQ} for the general theory of Hardy spaces on the infinite-dimensional torus and their natural connection to the theory of Dirichlet series.

\smallskip
\noindent\textbf{Sketch of the proof.} To make the underlying idea more transparent and to avoid technicalities associated with the Hardy spaces $H^p(\T^\infty)$, we first treat the case $p=2$ and then deduce the general case by applying a standard power trick. Now let $\mu$ be a Borel probability measure on $\C$ satisfying $z\in L^2(\mu)$, and assume that $U_\mu$ enjoys the properties (\textbf{S1})--(\textbf{S3}). Our aim is to find an $f\in H^2_0(\T)$ such that $\mu_f= \mu$. 

The proof begins by considering the set
\[
  \mathfrak F_\mu: = \left\{ F\in H_0^2(\T^\infty): U_F(w) \leq U_\mu(w), \forall w\in \C\right\},
\]
and the first main step is to establish the weak compactness for $\mathfrak F_\mu$.

\begin{proposition}\label{prop:compact}
The set $\mathfrak F_\mu$ is weakly compact in $H^2(\T^\infty)$ and it contains a nonzero function.
\end{proposition} 
\noindent It is easy to see that $tz_1 \in \mathfrak F_\mu$ as long as $t$ is sufficiently small. Indeed, this can be deduced from (\textbf{S1}) and (\textbf{S2}) together with the identity $U_{t z_1}(w)=\log \max\{t,|w|\}$ (scaling \eqref{eq:sphere-potential}). However, proving weak compactness requires a longer argument, and the details will be presented in Section~\ref{sec:compact}. 

The next step is to apply the following continuity-point lemma, which is a standard consequence of the Baire category theorem; see \cite[Lemma~6.3.4]{AK16} for example. 
\begin{lemma}\label{lem:point-continuity}
Let $\mathfrak F$ be a weakly compact set in a separable Hilbert space. Then the set of continuity points of the identity map 
\begin{align}\label{eq:identity-map-weak-norm}
  \text{id}: \Big(\mathfrak F,\, \textrm{weak topology}\Big) \longrightarrow \Big(\mathfrak F, \,\textrm{norm topology}\Big)\end{align} is a dense $G_\delta$ set (in $\mathfrak F$, equipped with the weak topology).
\end{lemma}

It turns out that every nonzero continuity point of \eqref{eq:identity-map-weak-norm},
with $\mathfrak F$ replaced by $\mathfrak F_\mu$, has distribution $\mu$.

\begin{proposition}\label{prop:continuity}
  Let $F$ be a nonzero weak-to-norm continuity point of the identity map $\text{id}: \mathfrak F_\mu \longrightarrow \mathfrak F_\mu$. Then the distribution of $F$ is $\mu$.
\end{proposition} 

\noindent The proof of Proposition~\ref{prop:continuity} is the most difficult part of this note, and the details will be presented in Section~\ref{sec:continuity}. Once Proposition~\ref{prop:continuity} has been established, we may put $f=F\circ\Phi$, where $\Phi$ is the measure-preserving map defined in Lemma \ref{lem:independent-inner-function-cor}. Then $f$ lies in $H^2_0(\T)$ and $\mu_f = \mu_F = \mu$.

The reader can rest assured that, apart from Lemma~\ref{lem:energy-lemma} below, the proof requires no advanced theory of logarithmic potentials. Nor will the proof involve any particularly lengthy estimates or calculations. Nevertheless, some familiarity with classical function theory on the polydisc, particularly with the Nevanlinna--Smirnov class as treated in Rudin's monograph \cite[Chapter~3]{Rudin1969}, will be helpful.

\section{Preliminaries on the Nevanlinna--Smirnov class}\label{sec:preliminary-NS}
The Nevanlinna--Smirnov class, denoted by $N^*(\T^d)$, is defined to be the closure in $L^*(\T^d)$ of the analytic polynomials in $d$ variables. Here the space $L^*(\T^d)$ consists of all measurable functions $F$ on $\T^d$ satisfying $\log(1+|F|)\in L^1(\T^d)$, and the (complete translation-invariant) metric on $L^*(\T^d)$ is given by $$\textrm{dist}(F,G):=\int_{\T^d}\log(1+|F-G|)\,dm_d.$$
It is clear that $H^p(\T^d) \subset N^*(\T^d)$ for every $p>0$. Moreover, similar to Hardy functions, each $F\in N^*(\T^d)$ can be naturally identified with a unique holomorphic function on $\D^d$, which we continue to denote by $F$, whose radial boundary values agree with $F$ almost everywhere on $\T^d$ and for which the family $\{\log(1+|F_r|):0<r<1\}$ is uniformly integrable on $\T^d$. Here, $F_r$ denotes the radial dilation of $F$ defined by $$F_r(\zeta):=F(r\zeta_1,\ldots,r\zeta_d), \qquad \zeta\in\T^d,\quad 0<r<1.$$ We also set $N^*_0(\T^d):= \{F\in N^*(\T^d): F(0)=0\}.$

Nevanlinna theory in several variables is discussed in detail in \cite[Chapter~3]{Rudin1969}. For later reference, we reformulate \cite[Theorems~3.2.4 and~3.3.5]{Rudin1969}, together with Rudin's generalization of the Frostman theorem \cite[Theorem 4]{Rudin}, as the following lemma.

\begin{lemma}\label{lem:Nevanlinna-results}
Let $d\geq 1$ and let $F$ be a nonconstant function in $N^*(\T^d)$. Then for every fixed $w\in\C$, the function $r \mapsto U_{F_r}(w)$ is nondecreasing and 
$$
  \log|F(0)-w| \leq U_{F_r}(w) \leq U_F(w).
$$
Moreover, there exists a polar set $E$ (depending only on $F$) such that
\[
  \lim_{r\to 1} U_{F_r}(w) = U_F(w), \quad w\in \C\setminus E.
\]
\end{lemma}

We also need the following continuity lemma, which may be familiar to experts. Here we include a quick proof using independent inner functions.

\begin{lemma}\label{lem:Nevanlinna-result-2}
  Let $d\geq 1$, and let $F$ be a nonconstant function in $N^*(\T^d)$. Then there exists a polar set $E$ (depending only on $F$) such that $$\lim_{n\to \infty} U_{G_n}(w) = U_F(w)$$ for every $w\in \C\setminus E$ and every sequence $(G_n)_{n\geq 1}$ converging to $F$ in $N^*(\T^d)$. 
\end{lemma}

\begin{proof}
Suppose first that $d=1$. For any fixed $w\in \C$, the zeros of $F-w$ are isolated, so we can choose a sequence $r_k \to 1$ such that $F-w$ has no zeros on any of the circles $|z|=r_k$. On each circle, we have $G_n\to F$ uniformly, and hence 
$$\liminf_{n\to \infty} U_{G_n}(w) \geq \liminf_{n\to\infty}U_{(G_n)_{r_k}}(w)= U_{F_{r_k}}(w).
$$ 
On the other hand, for each fixed $\varepsilon>0$, the (nonlinear) functional
$$
  G\longmapsto\int_{\T}\log\max\{\varepsilon,|G-w|\}\,dm
$$
is continuous on $N^*(\T)$. Therefore,
$$\limsup_{n\to \infty} U_{G_n}(w) \leq \limsup_{n\to \infty}\int_{\T}\log\max\{\varepsilon,|G_n-w|\}\,dm = \int_{\T}\log\max\{\varepsilon,|F-w|\}\,dm.$$ By letting $\varepsilon\to 0$, we see $$\limsup_n U_{G_n}(w)\le U_F(w).$$ In particular, $\lim_{n\to \infty}U_{G_n}(w)= U_F(w)$ whenever $\lim_{r\to 1}U_{F_r}(w) = U_F(w)$. By Lemma~\ref{lem:Nevanlinna-results}, the latter happens for every $w$ outside a polar set. This completes the proof for $d=1$.

For $d\geq2$, we set $f=F\circ\Phi$ and $g_n=G_n\circ\Phi$, where $\Phi$ is the measure-preserving map introduced in Lemma~\ref{lem:independent-inner-function-cor}. Since composition with $\Phi$ preserves analyticity and boundary distributions, we have $g_n\to f$ in $N^*(\T)$,
$U_{g_n}=U_{G_n}$, and $U_f=U_F$. Applying the one-variable conclusion to $f$ completes the proof.
\end{proof}

\section{Proof of necessity in Theorem~\ref{thm:main}}\label{sec:necessity}
In fact, the conditions (\textbf{S1})--(\textbf{S3}) are also necessary for $\mu$ to be the distribution of a nonzero function in $N^*_0(\T)$, and all of them follow from Lemma~\ref{lem:Nevanlinna-results} and Lemma~\ref{lem:Nevanlinna-result-2}.

Lemma \ref{lem:Nevanlinna-results} already ensures that $\mu_f$ satisfies (\textbf{S1}) for nonzero $f\in N^*_0(\T)$. To prove that $\mu_f$ satisfies (\textbf{S2}), one may choose $r<1$ so that $f$ has no zeros
on the circle $|z|=r$, and hence $\delta:=\min_{\zeta\in\T}|f(r\zeta)|>0$.
This implies $|f(r\zeta)-w|\geq\delta/2$ for $|w|\leq \delta/2$, and hence, for these $w$, $$U_f(w)\geq U_{f_r}(w)\geq\log(\delta/2).$$ For $|w|>\delta/2$, the same lower bound follows from (\textbf{S1}). This proves (\textbf{S2}). The necessity of (\textbf{S3}) is an immediate consequence of Lemma~\ref{lem:Nevanlinna-result-2}. Let $E$ be a polar set that satisfies $$\lim_{n\to \infty}U_{g_n}(w) = U_f(w)$$ for all $w\in \C\setminus E$ and all sequences $(g_n)_{n\geq 1}$ converging to $f$ in $N^*(\T)$. In particular, for any complex sequence $(w_n)_{n\geq 1}$ converging to $w\in \C\setminus E$, we have $$U_{f}(w_n)= \int_\T \log |f-w_n|dm = U_{f+(w-w_n)}(w) \longrightarrow U_f(w).$$ This shows $U_f$ is continuous at every point in $\C\setminus E$, which proves (\textbf{S3}).

\section{Proof of sufficiency in Theorem~\ref{thm:main}}
Throughout this section, $\mu$ is a given measure that satisfies the conditions (\textbf{S1})--(\textbf{S3}) in Theorem~\ref{thm:main}. As outlined in Section~\ref{sec:intro-sufficiency}, we divide the proof into three parts: establishing Propositions~\ref{prop:compact} and~\ref{prop:continuity} in the case $p=2$, and then passing to the general values of $p$.

\subsection{Proof of Proposition~\ref{prop:compact}}\label{sec:compact}
Let us begin by reviewing some basic facts and notation for the Hardy space $H^2(\T^\infty)$. Let $\mathbb Z^{(\infty)}$ be the dual group of $\T^\infty$, consisting of all finitely supported integer sequences. The positive cone of $\mathbb Z^{(\infty)}$ is given by $$\mathbb N_0^{(\infty)}:= \left\{ \alpha=(\alpha_1, \alpha_2, \ldots)\in \mathbb Z^{(\infty)}: \alpha_j\geq 0 \,\, \text{for all}\,\, j\right\}.$$ The multi-index notation is used in a standard way: for $z=(z_j)_{j\geq 1}\in \T^\infty$ and $\alpha=(\alpha_j)_{j \geq 1} \in \mathbb N_0^{(\infty)}$,
$$
   z^\alpha:=\prod_{j\geq 1}z_j^{\alpha_j}, \qquad 
   |\alpha|:=\sum_{j\geq 1} \alpha_j.
$$ In the case $p=2$, the monomials $\{z^\alpha: \alpha\in \mathbb N_0^{(\infty)}\}$ form an orthonormal basis for $H^2(\T^\infty)$. Thus every function $F\in H^2(\T^\infty)$ admits a unique Fourier series expansion $$ F=\sum_{\alpha\in \mathbb N_0^{(\infty)}} \widehat{F}(\alpha) z^\alpha, \quad \text{where } \,\, \widehat{F}(\alpha):= \int_{\T^\infty} F(z) \overline{z^\alpha} \,d m_\infty(z),$$ so that $\|F\|_2^2 = \sum_\alpha| \widehat{F}(\alpha)|^2$. In what follows, we denote by $\E_n$ the conditional expectation with respect to the $\sigma$-algebra generated by the first $n$ coordinates. In our case, $\E_n$ is the orthogonal projection from $H^2(\T^\infty)$ onto the closed subspace of functions depending only on the first $n$ coordinates, which we identify with $H^2(\T^n)$. For $0\leq r <1$, we also denote the radial dilation of $F$ via Fourier series by $$F_r := \sum_{\alpha\in \mathbb N_0^{(\infty)}} r^{|\alpha|}\widehat{F}(\alpha) z^\alpha \in H^2(\T^\infty). $$
In particular, if $F$ depends only on the first $n$ coordinates, then $F_r(z)=F(rz_1,\ldots,rz_n)$ is the usual radial dilation in $H^2(\T^n)$.

\begin{lemma}\label{lem:dilations}
For every $F\in H^2(\T^\infty)$, $n\geq 1$ and $r<1$, we have
$$
   U_{\mathbb E_n F}\leq U_F
   \quad\text{and}\quad
   U_{F_r}\leq U_F
   \quad\text{on }\C.
$$
In particular, if $F\in\mathfrak F_\mu$, then both $\mathbb E_n F$
and $F_r$ belong to $\mathfrak F_\mu$.
\end{lemma}

Lemma~\ref{lem:dilations} follows by a standard subharmonicity argument, as in \cite{CG86}. We omit the details. The next lemma gives a useful equivalent formulation of the inequality $U_\nu \leq U_\mu$ in terms of the $\varepsilon$-truncated logarithmic kernels.

\begin{lemma}\label{lem:Sundberg-lemma}
  For any two probability measures $\mu$ and $\nu$ on $\C$ with finite logarithmic moments, the condition $U_\nu\leq U_\mu$ is equivalent to
\begin{equation}\label{eq:truncated-potential-order}
   \int_{\C}\log \max\{|z-w|,\varepsilon\} \,d \nu(z) 
   \leq \int_{\C}\log \max\{|z-w|,\varepsilon\} \,d \mu(z),
   \quad w\in\C,\ \varepsilon>0.
\end{equation}
\end{lemma}
\begin{proof} 
  Indeed, combining Fubini's theorem with \eqref{eq:sphere-potential}, one has
$$
   \int_{\T}U_\mu (w+\varepsilon\zeta)\,dm(\zeta)
   =\int_{\C}\log \max\{|z-w|,\varepsilon\} \,d\mu(z).
$$
Now one implication follows by averaging over the circle, and the other follows by letting $\varepsilon\to 0$. 
\end{proof}

Now we are ready to present the proof of Proposition~\ref{prop:compact}.

\begin{proof}[Proof of Proposition~\ref{prop:compact}]
Let us first show that $\mathfrak F_\mu$ is bounded. To this end, we need the following elementary identity:
\begin{align}\label{eq:Fubini-1}
   |z|^2 = 4\int_0^\infty \varepsilon \, \log \max\{|z|/\varepsilon, 1\} \,d\varepsilon
   \qquad z\in \C.
\end{align}
Now suppose that $F\in \mathfrak F_\mu$. Then \eqref{eq:truncated-potential-order} holds with $\mu_F$ in place of $\nu$. Setting $w=0$ there and then subtracting $\log \varepsilon$ from both sides, we obtain 
\begin{align}\label{eq:Fubini-2}\int_\C \log \max\{|z|/\varepsilon, 1\} \, d\mu_F(z) \leq \int_\C \log \max\{|z|/\varepsilon, 1\} \, d\mu(z). 
\end{align}
Using \eqref{eq:Fubini-1} and \eqref{eq:Fubini-2}, together with Fubini's theorem, we conclude that
$$
   \|F\|_2^2 = \int_\C |z|^2 \, d\mu_F \leq\int_{\C}|z|^2\,d\mu(z)< \infty.
$$ This proves $\mathfrak F_\mu$ is bounded.

It remains to show that $\mathfrak F_\mu$ is weakly closed. By the Eberlein--{\v S}mulian theorem, we only need to show it is weakly sequentially closed. For each fixed $w\in \C$ and $\varepsilon>0$, we observe that the truncated logarithmic function $$z\longmapsto \log \max\{|z-w|,\varepsilon\}$$ is $1/\varepsilon$-Lipschitz. From this one can easily deduce that the (nonlinear) functional $$\Lambda_{w,\varepsilon}: F\longmapsto \int_\C \log \max\{|z-w|,\varepsilon\} \, d\mu_F$$ is norm continuous on $H^2(\T^\infty)$. Hence, by Lemma \ref{lem:Sundberg-lemma}, $$\mathfrak F_\mu = \bigcap_{w\in \C, \varepsilon>0} \bigg\{F\in H^2_0(\T^\infty): \Lambda_{w,\varepsilon}(F) \leq  \int_\C \log\max\{|z-w|,\varepsilon\} \, d\mu(z)\bigg\}$$ is norm closed. Now suppose that $(F_j)_{j\geq 1}$ is a sequence in $\mathfrak F_\mu$ converging weakly to $F$ in $H^2(\T^\infty)$. For each $n\geq 1$, we set $r_n=1-1/n$ and consider the operator $$T_n: H^2(\T^\infty) \to H^2(\T^\infty);\quad G \mapsto (\E_nG)_{r_n}.$$ It is clear that each $T_n$ is compact, and hence $T_nF_j\to T_n F$ in norm as $j \to \infty$. Since $\mathfrak F_\mu$ is norm closed, we conclude $T_nF \in \mathfrak F_\mu$ for each fixed $n$. Letting $n\to\infty$ and using norm closedness once more, we obtain $F\in\mathfrak F_\mu$. This completes the proof of Proposition~\ref{prop:compact}.
\end{proof}

\subsection{Proof of Proposition \ref{prop:continuity}}\label{sec:continuity}

Proposition~\ref{prop:continuity} will be established by contradiction. The first step is to show that, if $\mu_F\neq\mu$, then the set $\{w\in \C : U_F(w)<U_\mu(w)\}$ cannot be too small.

\begin{proposition}\label{prop:gap}
Suppose that $F\in\mathfrak F_\mu$ is nonzero, and that $\mu_F \neq \mu$. Then the set 
$$
   \big\{w\in\C:U_F(w)<U_\mu(w)\big\}
$$ has positive $\mu_F$-measure and is not polar.
\end{proposition}

\noindent The proof of Proposition~\ref{prop:gap} requires the following result in potential theory.

\begin{lemma}\label{lem:energy-lemma}
Let $\nu_+$ and $\nu_-$ be two Borel probability measures on $\C$, and let $\lambda := \nu_+ - \nu_-$. Suppose that
\begin{align}\label{eq:integrability-condition}
   \int_\C \int_\C \bigg|\log|z-w|\bigg|\,d|\lambda|(z)\,d|\lambda|(w)
   <\infty.
\end{align}
Then \begin{itemize} 
  \item [(i)] $|\lambda|(E)=0$ for all Borel polar sets $E$; 
  \item [(ii)] the energy 
$$
   \mathcal E(\lambda)
   :=\iint_{\C^2}\log\frac{1}{|z-w|}\,d\lambda(z)\,d\lambda(w)
$$
must be strictly positive, unless $\lambda=0$.
\end{itemize}
\end{lemma}

\noindent Assertion (i) follows from the definition of a polar set, while assertion (ii) is known as the energy lemma \cite[Remark~3]{FMT}. One physical interpretation of the energy lemma is that the electric field generated by a distribution $\nu_+$ of positive charges and a distribution $\nu_-$ of negative charges always carries positive energy unless $\nu_+$ and $\nu_-$ cancel exactly.

Note that if both $\nu_+$ and $\nu_-$ have finite second moments and satisfy (\textbf{S2}), then \eqref{eq:integrability-condition} holds. In particular, Lemma~\ref{lem:energy-lemma} applies to $\nu_+=\mu$ and $\nu_-=\mu_F$ for every nonzero $F\in H^2_0(\T^\infty)$.

\begin{proof}[Proof of Proposition~\ref{prop:gap}]
Put $\lambda=\mu-\mu_F$. Then it follows from the energy lemma and $U_\mu \geq U_F$ that
$$
   0<\mathcal E(\lambda)
    =-\int_{\C}\big( U_\mu-U_F\big)\,d\lambda
    \leq \int_{\C} \big(U_\mu-U_F\big)\,d\mu_F.
$$
This implies the set where $U_F<U_\mu$ has positive $\mu_F$-measure, and is therefore nonpolar by Lemma~\ref{lem:energy-lemma} (i).
\end{proof}

Recall that $\mathbb E_n$ denotes the conditional expectation onto the first $n$
coordinates, and $G_r$ denotes the radial dilation of $G$. Let us now turn to the key proposition in the construction of the
analytic martingale used in the final proof.

\begin{proposition}\label{prop:family}
Suppose that $G\in \mathfrak F_\mu$ is nonzero and depends only on the first $n$ variables. Then for each $0\leq r<1$, there exists a positive $\delta=\delta(G,n,r)$ such that 
$$
   G_r+a z_{n+1}\in\mathfrak F_\mu, \quad \text{for all }\,\, 0\leq a\leq \delta.
$$
\end{proposition}

\begin{proof}
Conditioning on the first $n$ variables and applying
\eqref{eq:sphere-potential} in the last coordinate $z_{n+1}$, one obtains
\begin{align}\label{eq:U-Gr+az}
   U_{G_r+a z_{n+1}}(w)
   =\int_{\T^n} \log \max \{|G_r(\zeta)-w|,a\} \,d m_n(\zeta).
\end{align} 
Now let ${\mathbf P}\big[\log|G-w|\big]$ be the Poisson extension
$$
   \mathbf{P}\big[\log|G-w|\big](z)
   :=\int_{\T^n}\log|G(\zeta)-w|\,P_z(\zeta)\,dm_n(\zeta), \quad z\in \D^{n}, 
$$
where $P_z(\zeta)$ is the product Poisson kernel 
$$
   P_z(\zeta)=\prod_{j=1}^n\frac{1-|z_j|^2}{|\zeta_j-z_j|^2}.
$$
The key point of the proof is to observe that
\begin{align}\label{eq:claim-inf-Poisson} 
 \inf_{w\in \C} \inf_{\zeta\in \T^n} \mathbf{P}\big[ \log |G-w|\big](r\zeta) > -\infty.
\end{align}
In fact, once the lower bound \eqref{eq:claim-inf-Poisson} is established, then there exists a positive $\delta$ such that $$\mathbf{P} \big[ \log|G-w| \big](r\zeta) \geq \log \delta, \quad w\in \C,\,\, \zeta\in \T^n.$$ On the other hand, by Poisson majorization for the subharmonic function $\log|G-w|$ (see \cite[Theorem~3.3.5]{Rudin1969}), we have
$$
   \mathbf{P}\big[\log|G-w|\big](r\zeta)\geq \log|G_r(\zeta)-w|, \quad w\in \C ,\,\, \zeta\in \T^n.
$$ Combining the above two estimates with \eqref{eq:U-Gr+az}, we conclude that for $0\leq a\leq \delta$,
\begin{align*} 
  U_{G_r+a z_{n+1}}(w) = &\int_{\T^n} \log \max \{|G_r(\zeta)-w|,a\} \,d m_n(\zeta)\\
  \leq & \int_{\T^n} \mathbf{P}\big[ \log |G-w|\big](r\zeta) \,d m_n(\zeta)\\
  = & \mathbf{P}\big[ \log |G-w|\big](0)= U_{G}(w),
\end{align*}
which implies $G_r+az_{n+1} \in \mathfrak F_\mu$ as desired.

Now it remains to show \eqref{eq:claim-inf-Poisson}. Write $\log$ as the difference of two nonnegative functions: $\log=\log^+-\log^-$. Since $$\|P_{r\zeta}\|_\infty \leq \left(\frac{1+r}{1-r}\right)^n=: C_{n,r},$$ we deduce that
$$
   \mathbf{P}[\log|G-w|](r\zeta)
   \geq -C_{n,r}\int_{\T^n}\log^-|G-w|\,dm_n.
$$ 
Therefore, to prove \eqref{eq:claim-inf-Poisson}, it suffices to show \begin{align}\label{eq:claim-log-}\sup_{w\in\C} \int_{\T^n} \log^- |G-w| dm_n <\infty.
\end{align} In fact, using the elementary inequality $$\log^+|a-b| \leq \log (1+|a|) + \log^+|b|,$$ we obtain
$$
\begin{aligned}
   \int_{\T^n}\log^-|G-w|\,dm_n
   &=\int_{\T^n}\log^+|G-w|\,dm_n-U_G(w)\\
   &\leq\int_{\T^n}\log(1+|G|)\,dm_n+\log^+|w|-U_G(w).
\end{aligned}
$$
Since $U_G$ satisfies (\textbf{S1}) and (\textbf{S2}), the function $\log^+ |w| - U_G(w)$ is uniformly bounded from above. This implies \eqref{eq:claim-log-}, and hence \eqref{eq:claim-inf-Poisson} follows.
\end{proof}

Let us now turn to the highlight of the proof of Proposition~\ref{prop:continuity}.

\begin{proof}[Final proof of Proposition~\ref{prop:continuity}]
Let $F\in\mathfrak F_\mu$ be a nonzero weak-to-norm continuity point of the identity map on $\mathfrak F_\mu$. Our aim is to show $\mu_F=\mu$. 

We prove this by contradiction, assuming that $\mu_F\neq\mu$. Then by Proposition~\ref{prop:gap}, the set where $U_F<U_\mu$ has positive $\mu_F$-measure, and is not polar. However, by \textbf{(S3)}, the set of discontinuities of $U_\mu$ is polar. As a consequence, there exists a point $w_0\in\operatorname{supp}\mu_F$ such that 
\begin{itemize}
  \item $U_F(w_0)<U_\mu(w_0)$;
  \item $U_\mu$ is continuous at $w_0$.
\end{itemize}
Since $U_F$ is upper semicontinuous, there exists $\delta>0$ such that
$$
   \sup_{B(w_0,2\delta)}U_F<\inf_{B(w_0,2\delta)}U_\mu.
$$
Here $B(w_0,2\delta)$ denotes the closed disc of radius $2\delta$ centered at $w_0$.
Next we choose a sequence $(\rho_n)_{n\geq 1}$ tending to one so that $(\E_n F)_{\rho_n}\to F$ in $H^2$. Then for each fixed $n$ (sufficiently large so that $\E_n F \neq 0$), an application of Proposition~\ref{prop:family} gives a positive $a_n<\delta$ such that
\begin{align}\label{eq:anzn-in-F}
   (\E_n F)_{\rho_n}+a_nz_{n+1}\in\mathfrak F_\mu .
\end{align}
Moreover, since the function $\max \{a_n,\delta-|(\E_n F)_{\rho_n}-w_0|\}$ is continuous on $\T^n$ and bounded below by $a_n>0$, an application of \cite[Theorem~3.5.3]{Rudin1969} gives a function $H_n\in H^\infty(\T^n)$ such that 
$$
   |H_n|=\max\left\{a_n,\delta-\Big|(\E_n F)_{\rho_n}-w_0\Big|\right\}
   \qquad\text{a.e. on }\T^n.
$$ 
As $a_n < \delta$, one has $$a_n \leq |H_n| \leq \delta, \qquad\text{a.e. on }\T^n.$$

Now we claim that $$(\E_n F)_{\rho_n}+z_{n+1}H_n\in\mathfrak F_\mu.$$ For $w\in B(w_0,\delta)$, we have $|H_n|\leq\delta$ a.e. on $\T^n$.
Applying \eqref{eq:sphere-potential} in the last coordinate and
then using Fubini's theorem, we obtain
\begin{align}
   U_{(\E_n F)_{\rho_n}+z_{n+1}H_n}(w)
   &= \int_{\T^n}\int_\T
      \log\bigl|(\E_n F)_{\rho_n}(\eta)+\zeta H_n(\eta) - w\bigr|
      \,dm(\zeta)\,dm_n(\eta) \nonumber \\ 
   &= \int_{\T^n}
      \log\max\bigl\{|(\E_n F)_{\rho_n}(\eta)-w|,|H_n(\eta)|\bigr\}
      \,dm_n(\eta). \label{eq:martingale-circle-mean}
\end{align}
Since $|H_n|\leq \delta$, the integral in \eqref{eq:martingale-circle-mean} is dominated by 
\begin{align*}
   &\int_{\T^n}
      \log\max\bigl\{|(\E_n F)_{\rho_n}(\eta)-w|,\delta\bigr\}
      \,dm_n(\eta) \\
   =& \int_\T\int_{\T^n}
      \log\bigl|(\E_n F)_{\rho_n}(\eta)+\delta\zeta -w\bigr|
      \,dm_n(\eta)\,dm(\zeta)\\ 
   =&\int_\T U_{(\E_n F)_{\rho_n}}(w-\delta\zeta)\,dm(\zeta). 
\end{align*}
If $w\in B(w_0,\delta)$, then $w-\delta\zeta \in B(w_0,2\delta)$ and hence $$U_{(\E_n F)_{\rho_n}}(w-\delta\zeta) \leq U_F(w-\delta\zeta)\leq \sup_{B(w_0,2\delta)} U_F < \inf_{B(w_0,2\delta)} U_\mu \leq U_\mu(w).$$ Combining this with the above estimates shows $$U_{(\E_n F)_{\rho_n}+z_{n+1}H_n} \leq U_\mu, \quad \text{on} \,\,B(w_0,\delta).$$
If $w\notin B(w_0,\delta)$, then the triangle inequality gives
$$
   |(\E_n F)_{\rho_n}-w|\geq \delta-|(\E_n F)_{\rho_n}-w_0|,
$$
and hence 
\begin{align*} 
  \max\Big\{\Big|(\E_n F)_{\rho_n}-w\Big|,|H_n|\Big\}=&\max\Big\{\Big|(\E_n F)_{\rho_n}-w\Big|,a_n, \,\delta- \Big|(\E_n F)_{\rho_n}-w_0 \Big|\Big\}\\
  =&\max\Big\{\Big|(\E_n F)_{\rho_n}-w\Big|,a_n\Big\}.
\end{align*}
Substituting this into \eqref{eq:martingale-circle-mean}, we obtain
\begin{align*} 
   U_{(\E_n F)_{\rho_n}+z_{n+1}H_n}(w)
   =&\int_{\T^n}
      \log\max\Big\{ \Big|(\E_n F)_{\rho_n}(\eta) -w\Big|, \, a_n\Big\}
      \,dm_n(\eta)\\
  =& \int_\T\int_{\T^n}
      \log\Big|(\E_n F)_{\rho_n}(\eta)+a_n\zeta  -w\Big|
      \,dm_n(\eta)\,dm(\zeta)\\
  =& U_{(\E_n F)_{\rho_n}+a_nz_{n+1}}(w).
\end{align*}
Since $(\E_n F)_{\rho_n}+a_nz_{n+1}\in \mathfrak F_\mu$ as in \eqref{eq:anzn-in-F}, we conclude that $$U_{(\E_n F)_{\rho_n}+z_{n+1}H_n} \leq U_\mu, \quad \text{outside} \,\,B(w_0,\delta).$$ Thus $(\E_n F)_{\rho_n}+z_{n+1}H_n \in \mathfrak F_\mu$, which proves the claim.

Finally, note that $(z_{n+1}H_n)_{n\geq1}$ is a weakly null sequence, and hence
$$
   (\E_n F)_{\rho_n}+z_{n+1}H_n \rightharpoonup F, \quad \text{weakly in $H^2(\T^\infty)$}.
$$ Since we have assumed that $F$ is a point of weak-to-norm continuity, this implies
$$
   (\E_n F)_{\rho_n}+z_{n+1}H_n \longrightarrow F
   \quad \text{in } H^2(\T^\infty).
$$
However, the first term already converges to $F$ in norm. This forces $\|H_n\|_2\to 0$. Passing to a common subsequence,
we may assume that $(\E_n F)_{\rho_n}\to F$ and $H_n\to0$ almost everywhere. But our choice of $H_n$ gives
$$
   \delta\leq |H_n|+|(\E_n F)_{\rho_n}-w_0|
   \qquad\text{almost everywhere}.
$$
Letting $n\to\infty$ along that subsequence, we see $|F-w_0|\geq\delta$ almost everywhere. This contradicts our assumption that $w_0\in\operatorname{supp}\mu_F$. Thus $\mu_F=\mu$, completing the proof of Proposition~\ref{prop:continuity}.
\end{proof}

\subsection{\texorpdfstring{From $p=2$ to general values}{From p=2 to general values}}
\label{sec:exponents}

As outlined in the introduction, transferring the construction from
$H^2(\T^\infty)$ to $H^2(\T)$ establishes the sufficiency part of Theorem~\ref{thm:main} for the case $p=2$. It remains to pass from $p=2$ to the other exponents in Theorem~\ref{thm:main}. The case $2<p \leq \infty$ follows trivially from the fact that $L^p(\T)\cap H^2(\T) = H^p (\T)$ and we omit the details.  

For the case $0<p<2$, we adopt the power trick used by Bishop in \cite[Section~9]{Bishop2005}. Let $n$ be a large integer so that $2/n\leq p$. Let $\mu$ be a Borel probability measure on $\C$ with finite $p$-th moment satisfying conditions (\textbf{S1})--(\textbf{S3}). Note that (\textbf{S2}) ensures that $\mu$ gives no mass to the origin. Consider the lift measure $\nu$ (via Riesz's representation theorem):
$$
  \int_\C h(z)\,d\nu(z)
    :=\int_\C \frac1n\sum_{u^n=z}h(u)\,d\mu(z),
$$
for positive continuous functions $h$.
Then the pushforward measure of $\nu$ under $z\mapsto z^n$ is exactly $\mu$, and it holds that $$\int_\C h(z^n) d\nu(z) =\int_\C h(z) d\mu(z).$$ In particular, 
$$
  \int_\C |z|^2\,d\nu(z)
       =\int_\C |z|^{2/n}\,d\mu(z)<\infty,
$$ and therefore the second moment of $\nu$ is finite.
Moreover, factoring $w^n-z$ over its $n$ roots gives $w^n-z=\prod_{u^n=z}(w-u)$.
Taking absolute values and then logarithms, we obtain
$$
   \sum_{u^n=z}\log|u-w|=\log|z-w^n|.
$$
As a consequence,
$$
\begin{aligned}
   U_\nu(w)
   &=\int_\C \log|z-w|\,d\nu(z)\\
   &=\frac1n\int_\C \sum_{u^n=z}\log|u-w|\,d\mu(z)\\
   &=\frac1n\int_\C \log|z-w^n|\,d\mu(z)
    =\frac1n U_\mu(w^n).
\end{aligned}
$$
This implies that $\nu$ also satisfies the conditions (\textbf{S1})--(\textbf{S3}), and hence (using the result for $p=2$) $\nu= \mu_g$ for some $g\in H^2_0(\T)$. Set $f:= g^n$. Then $f\in H^{2/n}_0(\T)$ and $\mu_f= \mu$. Since $\mu$ has finite $p$-th moment and $H^{2/n}_0(\T) \cap L^p(\T) = H^p_0(\T)$, we conclude that $f\in H^p_0(\T)$.

\section{Further problems}

Observe that conditions (\textbf{S1})--(\textbf{S3}) are preserved under convex combinations. Thus we have the following corollary of Theorem~\ref{thm:main}.
\begin{corollary}\label{cor:1}
  For $0<p\leq \infty$, the set $\mathcal{M}_p:=\{\mu_f: f\in H^p_0(\T),\,\, 0<\|f\|_p \leq 1\}$ is convex.
\end{corollary}
\noindent Thus one may naturally ask: \emph{which functions $f$ give rise to the extreme points of $\mathcal M_p$?} Note that a direct proof of this corollary is far from trivial, since it already recovers the counterexamples to Rudin's orthogonality conjecture constructed by Sundberg~\cite{Sundberg} and Bishop~\cite{Bishop2005}.

In addition, it is also natural to ask how to characterize the distributions of
functions in other classical spaces of analytic functions. In particular, we find that it is especially interesting to consider boundary distributions for functions in the Dirichlet space
$$
\mathcal D
=\left\{f\in\operatorname{Hol}(\mathbb D):
  \int_{\mathbb D}|f'|^2\,dA <\infty\right\},
$$
where $dA$ is normalized area measure on $\D$. Since $\mathcal D\subset H^2$, 
the boundary distribution $\mu_f$ of every nonzero $f\in\mathcal D$ vanishing at the origin must satisfy (\textbf{S1})--(\textbf{S3}). So we are curious about how the additional regularity imposed by the Dirichlet integral is reflected in the logarithmic potential of $\mu_f$ or in other
properties.

\appendix

\section*{Appendix: A counterexample to Sundberg's conjecture}\label{app:counterexample}

This section presents a construction of a compactly supported probability measure $\mu$ whose logarithmic potential satisfies (\textbf{S1}) and (\textbf{S2}), but not (\textbf{S3}).

Let $\{a_j\}_{j=1}^\infty$ be a countable dense subset of the closed disc $B(0,1/e)$, and define the measure $\nu=\sum_{j=1}^{\infty}2^{-j}\delta_{a_j}$, where $\delta_{a_j}$ denotes the Dirac measure at $a_j$.
Then it is clear that
$$
	U_\nu(w)=\sum_{j=1}^\infty 2^{-j} \log|w-a_j|, \quad w\in \C.
$$
In particular, $U_\nu(a_j)=-\infty$ for each $j$. Moreover, since $|w-a_j|\leq 2/e$ whenever $|w|\leq 1/e$, it follows that
\begin{align*}
	\int_{|w|\leq 1/e} U_\nu(w) dA(w)
	=&\sum_{j=1}^\infty 2^{-j} \int_{|w|\leq 1/e} \log|w-a_j| dA(w)\\
	\geq&\sum_{j=1}^\infty 2^{-j} \int_{|z|\leq 2/e} \log|z| dA(z)\\
	=&2 \int_{0}^{2/e} r \log r dr>-\infty.
\end{align*}
This implies that $U_\nu(w)>-\infty$ for almost every $w\in B(0,1/e)$. Thus we can choose $N\geq 1$ sufficiently large so that $$E:= \left\{ w\in B(0,1/e) : U_\nu(w) \geq -N\right\}$$ has strictly positive area measure. Hence $E$ is not polar.

Now we define $$U(w)=\max\left\{\log |w|,\, \frac{U_{\nu}(w)}{2N}, \,-1\right\}.$$ We claim that 
\begin{itemize} 
   \item [(1)] $U$ satisfies (\textbf{S1}) and (\textbf{S2}), but not (\textbf{S3});
   \item [(2)] $U=U_\mu$ for some Borel probability measure $\mu$.
\end{itemize}

\noindent Indeed, it is clear that $U$ satisfies Sundberg's conditions (\textbf{S1}) and (\textbf{S2}). 
To see $U$ fails to satisfy (\textbf{S3}), we just need to observe that $U(a_j)=-1$ for each $j$, whereas $U(w)\geq -1/2$ for each $w\in E$. The density of $\{a_j\}$ in $B(0,1/e)$ now implies that $U$ is discontinuous at every point of $E$, and (\textbf{S3}) fails.

The proof of the second claim uses only the fact that $U$ is subharmonic and equals $\log|w|$ outside a bounded disc. This implication is a classical exercise, and we include the proof here. Applying the Riesz decomposition theorem for subharmonic functions \cite[Theorem~3.7.9]{Ransford}, one can write
$$
	U(w)=h(w)+U_\mu(w),  \quad w\in \C,
$$
where $h$ is harmonic, and $\mu=\Delta U/(2\pi)$ (the Laplacian is taken in the sense of distributions). Since $U$ is subharmonic on $\C$ and it is harmonic outside $B(0,10)$, we conclude that $\mu$ is positive and compactly supported on $B(0,10)$. Thus when $|w|\to \infty$, it holds that
\begin{align*}
	U_\mu(w)= &\int_\C \log|z-w|d\mu(z)\\
   =& \mu(\C)\log|w|+\int_{\C} \log\left| 1-\frac{z}{w} \right| d\mu(z)\\
	=&\mu(\C)\log|w|+o(1).
\end{align*}
This implies 
$$
	h(w)=(1-\mu(\C))\log|w|+o(1),
	\qquad
	|w|\to\infty.
$$
By Liouville's theorem, we conclude  $h\equiv0$ and hence $\mu(\C)=1$.
This proves the second claim, and the proof is completed.

\smallskip
\noindent\textbf{Authors' comments on the proof.}
In the proof of sufficiency, an idea worth pausing to appreciate, in the authors' opinion, is to lift
the problem from the unit circle to the infinite-dimensional torus. In fact, what really makes this ``lift-then-back'' strategy useful is the natural \emph{martingale structure} on $\T^\infty$, which plays an important role in the proof of Proposition~\ref{prop:continuity}. To the best of the authors' knowledge, the idea of lifting a problem from $\T$ to $\T^\infty$ and using the martingale structure there goes back at least to Bourgain's proof \cite{Bourgain} that $L^1(\T)$ embeds isomorphically into $L^1(\T)/H^1(\T)$; see also M\"uller's monograph \cite[Chapter 3]{Muller2022} for further discussion of this remarkable result. This strategy was also further developed by Pisier to resolve Halmos's similarity problem \cite{Pisier97}.  

We also point out that one can carry out the proof of Theorem~\ref{thm:main} without using independent inner functions by replacing each new independent variable by a high-frequency monomial and appealing to asymptotic independence at each step. However, even though independent inner functions would no longer appear explicitly, the underlying idea would be the same, and the argument would involve additional technical details. In fact, independent inner functions can simplify arguments that use high frequencies to simulate independence on $\T$ in some earlier work; for example, we find that independent inner functions can be used to considerably simplify Bourgain's arguments in \cite[Section 4]{Bourgain}. 

Moreover, it is not surprising that Theorem~\ref{thm:main} can be extended to both the Nevanlinna--Smirnov class and the full Nevanlinna class. The proofs follow the same overall strategy, although several steps require modification and draw on the theory of the Nevanlinna--Smirnov class in infinitely many variables, which was developed by Guo, Ni, and Zhou in \cite{GNZ}. However, we think that presenting this note in the Nevanlinna setting would make the main argument considerably less accessible to readers unfamiliar with Nevanlinna theory or with function theory in infinitely many variables.

\smallskip
\noindent\textbf{AI Disclosure and Major Improvements.} 
Apart from suggesting the use of the existence of independent inner functions to address Sundberg's problem, the authors contributed no essential mathematical ideas before OpenAI's ChatGPT-6.0 Astra provided the initial proof of Theorem~\ref{thm:main}.

Our main simplification was to replace Astra's direct iterative construction of $F$ with a purely functional-analytic argument by contradiction using weak compactness and the continuity-point lemma. It should be noted that Astra's original construction is somewhat closer in spirit to Sundberg's weak approximation argument in \cite[Theorem~1]{Sundberg}. But we believe that the continuity-point lemma makes the structure of $\mathfrak F_\mu$ clearer.%
\begingroup
\renewcommand{\thefootnote}{\fnsymbol{footnote}}%
\footnote[2]{In fact, one can further prove that the functions
$F\in H^2(\T^\infty)$ with distribution $\mu$ are precisely the points
of weak-to-norm continuity of the identity map on $\mathfrak F_\mu$.}%
\endgroup

We have independently verified all the arguments and would be delighted to share our current understanding of the proof and discuss possible further applications of Theorem~\ref{thm:main}, whether in seminar talks, by email, or in informal discussions. The final manuscript was written and organized entirely by the authors, who take full responsibility for its contents. 

\smallskip
\noindent\textbf{Funding.} This work was supported by the National Key R\&D Program of China (2024YFA1013400), and the National Natural Science Foundation of China (Grant No.~12231005, No.~124B2005).

	\bigskip
	\begingroup
	\small
	\noindent\textbf{Xiangdi Fu}\\
	School of Fundamental Physics and Mathematical Sciences,
	Hangzhou Institute for Advanced Study, University of Chinese Academy of Sciences,
	Hangzhou 310024, China\\
	\textit{Email address:}
	\href{mailto:xdfu@ucas.ac.cn}{\nolinkurl{xdfu@ucas.ac.cn}}
	
	\medskip
	\noindent\textbf{Dilong Li}\\
	School of Mathematical Sciences, Fudan University,
	Shanghai 200433, China\\
	\textit{Email address:}
	\href{mailto:dlli23@m.fudan.edu.cn}{\nolinkurl{dlli23@m.fudan.edu.cn}}
	
	\medskip
	\noindent\textbf{Kenan Zhang}\\
	School of Mathematical Sciences, Fudan University,
	Shanghai 200433, China\\
	\textit{Email address:}
	\href{mailto:knzhang21@m.fudan.edu.cn}{\nolinkurl{knzhang21@m.fudan.edu.cn}}
	\endgroup

\end{document}